\documentclass[11pt,a4paper]{amsart}
\usepackage[T1]{fontenc}
\usepackage[utf8]{inputenc}
\usepackage{lmodern}
\usepackage{amsmath,amssymb,amsthm,mathtools}
\usepackage[a4paper,margin=1.15in]{geometry}
\usepackage{enumitem}
\usepackage{microtype}
\usepackage[colorlinks=true,linkcolor=blue,citecolor=blue,urlcolor=blue]{hyperref}

\newtheorem{theorem}{Theorem}[section]
\newtheorem{lemma}[theorem]{Lemma}
\newtheorem{proposition}[theorem]{Proposition}
\newtheorem{corollary}[theorem]{Corollary}
\theoremstyle{definition}
\newtheorem{definition}[theorem]{Definition}
\newtheorem{example}[theorem]{Example}
\newtheorem{question}[theorem]{Question}
\theoremstyle{remark}
\newtheorem{remark}[theorem]{Remark}
\numberwithin{equation}{section}

\newcommand{\Z}{\mathbb{Z}}
\newcommand{\Q}{\mathbb{Q}}
\newcommand{\PP}{\mathbb{P}}
\newcommand{\F}{\mathbb{F}}
\newcommand{\ob}{\overline{\omega}}
\newcommand{\Uu}{\mathrm{U}}
\newcommand{\Tf}{\mathrm{Tf}}
\newcommand{\Dd}{\mathrm{D}}
\newcommand{\Th}{\mathrm{Th}}
\newcommand{\rk}{\mathrm{rk}}
\newcommand{\cK}{\mathcal{K}}
\newcommand{\cU}{\mathcal{U}}
\newcommand{\Kfin}{\cK_{\mathrm{fin}}}
\newcommand{\Kfg}{\cK_{\mathrm{fg}}}
\newcommand{\Kart}{\cK_{\mathrm{art}}}
\newcommand{\Kmm}{\cK_{\mathrm{mm}}}
\newcommand{\Kft}{\cK_{\mathrm{ft}}}
\newcommand{\Kz}{\cK_{0}}
\newcommand{\Zpinf}[1]{\Z(#1^{\infty})}
\newcommand{\loc}[1]{\Z_{(#1)}}
\newcommand{\dd}{\mathfrak{d}}
\newcommand{\eqs}[1]{^{=}_{#1}}
\newcommand{\Ktor}{\cK_{\mathrm{tor}}}
\newcommand{\Kprof}{\cK_{\mathrm{prof}}}

\begin{document}

\title[Pseudo-minimax and pseudo-finitely generated abelian groups]{Pseudo-minimax and pseudo-finitely generated\\ abelian groups}

\author{Zhebey G. Fazyl and Nurlan D. Markhabatov}
\address{L.N. Gumilyov Eurasian National University, Astana, Kazakhstan}
\email{fzhebey@gmail.com, markhabatov@gmail.com}


\begin{abstract}
We show that every abelian group is elementarily equivalent to a non-principal ultraproduct of minimax abelian groups; the factors can be taken to be finite direct sums of groups of the forms $\Z(p^n)$, $\Zpinf{p}$ and $\Z[1/N]$. Consequently, a first-order sentence holds in all abelian groups if and only if it holds in all minimax abelian groups. Among the classes of abelian groups closed under isomorphism and under subgroups, the class of minimax groups is the least one with this property. Finitely generated groups do not suffice: we prove that an abelian group $A$ is elementarily equivalent to an ultraproduct of finitely generated abelian groups if and only if there is $k\in\omega\cup\{\infty\}$ such that $\Tf(p;A)=\Dd(p;A)+k$ for all primes $p$, where $\Tf$ and $\Dd$ are the Szmielew invariants; equivalently, $A\equiv\Z^{(\kappa)}\oplus B$ for some $\kappa\le\omega$ and some pseudofinite abelian group $B$. This gives an explicit axiomatization of the elementary theory of the class of finitely generated abelian groups. Analogous criteria are obtained for Artinian groups, for groups with finite torsion subgroup, and for direct sums of finitely generated and Artinian groups; the first two classes are shown to have the same theories as the classes of torsion and of profinite abelian groups.
\end{abstract}

\maketitle

\section{Introduction}

A structure is called \emph{pseudofinite} if every first-order sentence true in it has a finite model or, equivalently, if it is elementarily equivalent to an ultraproduct of finite structures.\footnote{Many authors require in addition that a pseudofinite structure be infinite. We do not: in this paper finite groups are pseudofinite.} The notion goes back to the work of Ax on finite fields \cite{Ax}; see \cite{Vaa,Mac}. It is an instance of a general scheme which, on the level of theories, is studied under the name of \emph{approximations of theories} \cite{Sud,MS}: a theory $T$ is approximated by a family $\mathcal{T}$ of theories if $T\notin\mathcal{T}$ and every sentence of $T$ belongs to some member of $\mathcal{T}$. On the level of structures the scheme reads as follows. Given a class $\cK$ of structures of a fixed language, a structure $M$ is \emph{pseudo-$\cK$} if every sentence true in $M$ is true in some member of $\cK$; equivalently, if $M$ is elementarily equivalent to an ultraproduct of members of $\cK$.

For abelian groups elementary equivalence is completely described by the Szmielew invariants \cite{Szm,EF}, and this makes questions about approximations accessible. The models of the elementary theories of the classes of finite, of torsion and of profinite abelian groups were characterized by Basarab \cite{Bas75,Bas77}; in the above terminology these are the pseudofinite, the pseudo-torsion and the pseudo-profinite abelian groups (see also \cite[\S3]{HR}). Approximations of theories of abelian groups and their pseudofiniteness first were studied in terms of the Szmielew invariants by Pavlyuk and Sudoplatov \cite{PS18,PS19,PS20}. A criterion of pseudofiniteness in terms of these invariants is also stated in \cite{FM}, and the groups which are pseudo-$\cK$ for the class $\cK$ of finite cyclic groups are described in \cite[Appendix~B]{dE}. Other approximations of the group are studied in \cite{OHAFP}. For approximations in other classes of structures see, for instance, \cite{KPS1,KPS2,KPS3,KPS4,KPS5,Mar22,Mar25}.

Not every abelian group is pseudofinite. In a finite group every injective endomorphism is surjective; hence the sentence saying that the map $x\mapsto 2x$ is surjective provided it is injective holds in all finite abelian groups, and it fails in $\Z$ \cite{Mac}. This suggests the following question.

\begin{quote}
\emph{Which natural classes $\cK$ of ``small'' abelian groups have the property that every abelian group is pseudo-$\cK$?}
\end{quote}

The class of finitely generated groups is too small: a surjective endomorphism of a finitely generated abelian group is injective, so the sentence ``if $pA=A$ then $A[p]=0$'' holds in all finitely generated abelian groups, but it fails in the quasicyclic group $\Zpinf{p}$. Dually, an injective endomorphism of an Artinian group is surjective, so the sentence ``if $A[p]=0$ then $pA=A$'' holds in all Artinian abelian groups and fails in $\Z$. The smallest class of abelian groups which contains the finitely generated and the Artinian ones and is closed under extensions is the class of \emph{minimax} groups \cite{Baer,Rob,LR}. Minimax groups have been studied mainly in the soluble case; besides the monographs \cite{Rob,LR} see, for instance, \cite{BL} on subnormal and quasinormal subgroups of soluble minimax groups, \cite{Raz} on products of such groups, and \cite{DM} on residual finiteness growth. Our first result shows that the class of minimax abelian groups answers the question.

\begin{theorem}\label{thm:intro-mm}
Every abelian group is elementarily equivalent to a non-principal ultraproduct of minimax abelian groups. More precisely, for every abelian group $A$ there is a sequence $(A_i)_{i\ge 1}$ of groups, each of which is a finite direct sum of groups of the forms $\Z(p^n)$, $\Zpinf{p}$ and $\Z[1/N]$, such that $A\equiv\prod_{i\ge1}A_i/\cU$ for every non-principal ultrafilter $\cU$ on the set of positive integers.
\end{theorem}

\begin{corollary}\label{cor:intro-mm}
A sentence of the language of groups holds in all abelian groups if and only if it holds in all minimax abelian groups.
\end{corollary}

The groups $A_i$ are given explicitly in terms of the Szmielew invariants of $A$ (Theorem~\ref{thm:mm}). The point is that the groups $\loc{p}$ and $\Q$, which occur in Szmielew's canonical forms and are not minimax, are limits of minimax groups $\Z[1/N]$, where $N$ runs through suitable sequences of integers.

The class of minimax groups cannot be replaced by a smaller one, as long as one considers classes closed under subgroups.

\begin{theorem}\label{thm:intro-min}
Let $\cK$ be a class of abelian groups which is closed under isomorphism and under subgroups. Then every abelian group is pseudo-$\cK$ if and only if $\cK$ contains all minimax abelian groups.
\end{theorem}

The proof shows that for every minimax group $A$ there is a sentence which has an abelian model and all of whose abelian models contain a copy of $A$; this property characterizes minimax groups (Corollary~\ref{cor:forced}). Closure under subgroups is essential in Theorem~\ref{thm:intro-min}: for example, the group $\Z$ can be removed from the list of summands in Theorem~\ref{thm:intro-mm} (Remark~\ref{rem:notmin}).

Our second topic is the class of finitely generated groups. Recall that for a prime $p$ the Szmielew invariants $\Tf(p;A)$ and $\Dd(p;A)$ are the limits, as $n\to\infty$, of the dimensions of the $\F_p$-vector spaces $p^nA/p^{n+1}A$ and $(p^nA)[p]$; they take values in $\ob=\omega\cup\{\infty\}$.

\begin{theorem}\label{thm:intro-fg}
For an abelian group $A$ the following conditions are equivalent.
\begin{enumerate}[label=\textup{(\arabic*)}]
\item $A$ is elementarily equivalent to an ultraproduct of finitely generated abelian groups.
\item There is $k\in\ob$ such that $\Tf(p;A)=\Dd(p;A)+k$ for every prime $p$.
\item $A\equiv\Z^{(\kappa)}\oplus B$ for some cardinal $\kappa\le\omega$ and some pseudofinite abelian group $B$.
\end{enumerate}
\end{theorem}

For a finitely generated group of rank $k$ the dimension of the cokernel of multiplication by $p$ on $p^nA$ equals the dimension of its kernel plus $k$, whatever the prime $p$; condition (2) says that this relation, with one and the same $k$ for all primes, persists in the limit. The case $k=0$ is the criterion of pseudofiniteness: $A$ is pseudofinite if and only if $\Tf(p;A)=\Dd(p;A)$ for every prime $p$. Theorem~\ref{thm:intro-fg} is proved in Section~\ref{sec:fg}, where we also describe the torsion-free, the torsion and the divisible pseudo-finitely generated groups (Corollary~\ref{cor:special}) and give an explicit axiomatization of the theory of all finitely generated abelian groups (Corollary~\ref{cor:axioms}).

In Section~\ref{sec:other} the same method is applied to three further classes. An abelian group $A$ is pseudo-Artinian if and only if $\Tf(p;A)\le\Dd(p;A)$ for all $p$; it is elementarily equivalent to an ultraproduct of groups with finite torsion subgroups if and only if $\Tf(p;A)\ge\Dd(p;A)$ for all $p$; and it is elementarily equivalent to an ultraproduct of direct sums of finitely generated and Artinian groups if and only if $\Tf(p;A)\le\Dd(p;A)+\Tf(q;A)$ for all primes $p$ and $q$. In particular, a group is pseudofinite if and only if it is both pseudo-finitely generated and pseudo-Artinian. None of these classes approximates all abelian groups: for distinct primes $p$ and $q$ the group $\loc{p}\oplus\Zpinf{q}$ satisfies none of the above conditions. Moreover, the classes of Artinian groups and of groups with finite torsion subgroup have the same elementary theories as the classes of all torsion and of all profinite abelian groups, respectively (Proposition~\ref{prop:torprof}); this relates the first two criteria to the results of Basarab \cite{Bas77}.

The approximation results are derived from Szmielew's theorem and from one computation, the Realization Lemma~\ref{lem:real}. Section~\ref{sec:prel} contains the preliminaries, Section~\ref{sec:mm} the proofs of Theorems~\ref{thm:intro-mm} and~\ref{thm:intro-min}, and Section~\ref{sec:concl} some concluding remarks and a question.

\section{Preliminaries}\label{sec:prel}

\subsection{Conventions}
Throughout, ``group'' means abelian group. Groups are written additively and are considered as structures of the language $L=\{+,-,0\}$; elementary equivalence is denoted by $\equiv$. We write $\omega=\{0,1,2,\dots\}$ and $\ob=\omega\cup\{\infty\}$. The set $\ob$ is ordered so that $\infty$ is its largest element, addition is extended by $x+\infty=\infty+x=\infty$, and the sum of infinitely many elements of $\ob$ is the supremum of the finite partial sums. For $x\le y$ in $\ob$ there is $z\in\ob$ with $x+z=y$. For $x\in\ob$ and $i\in\omega$ we put $x\wedge i=\min\{x,i\}$. A sequence $(x_i)_{i\ge1}$ in $\ob$ \emph{converges} to $x\in\ob$ if either $x\in\omega$ and $x_i=x$ for all but finitely many $i$, or $x=\infty$ and for every $m\in\omega$ we have $x_i\ge m$ for all but finitely many $i$.

The set of primes is denoted by $\PP$; the letters $p,q,r$ always denote primes, and $q_i$ is the $i$-th prime, so that $q_1=2$. For a group $A$ and an integer $m\ge1$ we put $mA=\{ma: a\in A\}$ and $A[m]=\{a\in A: ma=0\}$. A group $A$ is \emph{bounded} if $mA=0$ for some $m\ge1$. As usual, $\Z(m)$ is the cyclic group of order $m$, $\Zpinf{p}$ is the quasicyclic $p$-group, $\loc{p}$ is the group of rationals with denominators prime to $p$, and $\Z[1/N]$ is the group of rationals whose denominators are powers of the integer $N\ge1$. By $A^{(\kappa)}$ we denote the direct sum of $\kappa$ copies of $A$; for finite $\kappa$ we also write $A^{\kappa}$. If $V$ is a vector space over $\F_p$, then $\dim V\in\ob$ denotes its dimension if the latter is finite, and $\infty$ otherwise.

\subsection{Szmielew invariants}
Let $A$ be a group, $p$ a prime and $n\in\omega$. The groups $(p^nA)[p]/(p^{n+1}A)[p]$, $p^nA/p^{n+1}A$ and $(p^nA)[p]$ are vector spaces over $\F_p$, and we put
\begin{gather*}
\Uu(p,n;A)=\dim\,(p^nA)[p]/(p^{n+1}A)[p],\\
\Tf(p,n;A)=\dim\,p^nA/p^{n+1}A,\qquad
\Dd(p,n;A)=\dim\,(p^nA)[p].
\end{gather*}
We call these elements of $\ob$ the \emph{level invariants} of $A$.

\begin{lemma}\label{lem:rec}
Let $A$ be a group, $p$ a prime and $n\in\omega$.
\begin{enumerate}[label=\textup{(\roman*)}]
\item $\Tf(p,n;A)=\Uu(p,n;A)+\Tf(p,n+1;A)$ and $\Dd(p,n;A)=\Uu(p,n;A)+\Dd(p,n+1;A)$.
\item Put $\Tf(p;A)=\min_{m}\Tf(p,m;A)$ and $\Dd(p;A)=\min_{m}\Dd(p,m;A)$. Then
\[
\Tf(p,n;A)=\Tf(p;A)+\sum_{m\ge n}\Uu(p,m;A),\qquad
\Dd(p,n;A)=\Dd(p;A)+\sum_{m\ge n}\Uu(p,m;A).
\]
\item If $\Uu(p,m;A)\ne0$ for infinitely many $m$, then $\Tf(p;A)=\Dd(p;A)=\infty$.
\item Let $P$ be the $p$-component of the torsion subgroup of $A$. Then $(p^nA)[p]=(p^nP)[p]$. If $\Uu(p,m;A)=0$ for all $m\ge n$, then the group $p^nP$ is divisible.
\end{enumerate}
\end{lemma}

\begin{proof}
(i) The second equality holds because $(p^{n+1}A)[p]$ is a subspace of $(p^nA)[p]$ whose quotient has dimension $\Uu(p,n;A)$. For the first one, multiplication by $p$ induces a surjection of $p^nA/p^{n+1}A$ onto $p^{n+1}A/p^{n+2}A$. If $x\in p^nA$ and $px\in p^{n+2}A$, then $px=py$ for some $y\in p^{n+1}A$, so $x-y\in(p^nA)[p]$. Hence the kernel of this surjection is $((p^nA)[p]+p^{n+1}A)/p^{n+1}A$, which is isomorphic to $(p^nA)[p]/(p^{n+1}A)[p]$ because $(p^nA)[p]\cap p^{n+1}A=(p^{n+1}A)[p]$.

(ii) By (i) the sequence $\Tf(p,m;A)$ is non-increasing in $m$, and for all $N\ge n$
\begin{equation}\label{eq:rec}
\Tf(p,n;A)=\sum_{n\le m<N}\Uu(p,m;A)+\Tf(p,N;A).
\end{equation}
If $\sum_{m\ge n}\Uu(p,m;A)=\infty$, then \eqref{eq:rec} shows that $\Tf(p,n;A)$ is not smaller than any finite partial sum, so $\Tf(p,n;A)=\infty$ and both sides of the required equality are infinite. Otherwise there is $N_0\ge n$ with $\Uu(p,m;A)=0$ for all $m\ge N_0$; then $\Tf(p,N;A)=\Tf(p,N_0;A)=\Tf(p;A)$ for all $N\ge N_0$ by (i), and \eqref{eq:rec} with $N=N_0$ is the required equality. The argument for $\Dd$ is the same.

(iii) follows from (ii).

(iv) If $x=p^na$ and $px=0$, then $p^{n+1}a=0$, so $a\in P$; this proves the first assertion. Suppose that $\Uu(p,m;A)=0$ for all $m\ge n$, and let $G=p^nP$. Then $G[p]=(p^nA)[p]=(p^{n+j}A)[p]=(p^jG)[p]$ for all $j\in\omega$. We show by induction on $e$ that every element $x\in G$ of order $p^e$ belongs to $pG$. This is clear for $e=0$. If $e\ge1$, then $p^{e-1}x\in G[p]\subseteq p^eG$, so $p^{e-1}x=p^ey$ for some $y\in G$; the order of $x-py$ divides $p^{e-1}$, hence $x-py\in pG$ by the induction hypothesis, and $x\in pG$. Thus $G=pG$, and a $p$-group with this property is divisible.
\end{proof}

The elements $\Uu(p,n;A)$, $\Tf(p;A)$, $\Dd(p;A)$ of $\ob$ are the \emph{Szmielew invariants} of $A$; see \cite{Szm,EF} and \cite[Appendix~A.2]{Hod}.

\begin{theorem}[Szmielew]\label{thm:Szm}
Two abelian groups $A$ and $B$ are elementarily equivalent if and only if $\Uu(p,n;A)=\Uu(p,n;B)$, $\Tf(p;A)=\Tf(p;B)$ and $\Dd(p;A)=\Dd(p;B)$ for all $p\in\PP$ and $n\in\omega$, and either both $A$ and $B$ are bounded or both are unbounded.
\end{theorem}

The clause on boundedness cannot be omitted: the trivial group and $\Q$ have the same invariants. By Lemma~\ref{lem:rec}(ii) the level invariants of a group determine its Szmielew invariants and are determined by them. The level invariants are more convenient for us, since they are first-order expressible. Let $p$ be a prime, $n\in\omega$ and $m\ge1$. Let $C_m$ be the set of all non-zero tuples $c=(c_1,\dots,c_m)$ with $c_j\in\{0,\dots,p-1\}$, and write $c\cdot\bar x$ for the term $c_1x_1+\dots+c_mx_m$ in the variables $\bar x=(x_1,\dots,x_m)$. Consider the sentences
\begin{align*}
\tau_{p,n,m}&:\quad \exists\bar x\bigwedge_{c\in C_m}\forall y\;\bigl(p^n(c\cdot\bar x)\ne p^{n+1}y\bigr),\\
\delta_{p,n,m}&:\quad \exists\bar x\,\Bigl(\,\bigwedge_{j\le m}p^{n+1}x_j=0\;\wedge\bigwedge_{c\in C_m}p^n(c\cdot\bar x)\ne0\Bigr),\\
\upsilon_{p,n,m}&:\quad \exists\bar x\,\Bigl(\,\bigwedge_{j\le m}p^{n+1}x_j=0\;\wedge\bigwedge_{c\in C_m}\forall y\;\bigl(p^n(c\cdot\bar x)\ne p^{n+1}y\bigr)\Bigr),
\end{align*}
and let $\tau_{p,n,0}$, $\delta_{p,n,0}$, $\upsilon_{p,n,0}$ be any valid sentence. We also put $\tau\eqs{p,n,m}=\tau_{p,n,m}\wedge\neg\tau_{p,n,m+1}$, and similarly for $\delta$ and $\upsilon$.

\begin{lemma}\label{lem:sent}
For every group $A$, every prime $p$ and all $n,m\in\omega$,
\begin{align*}
A\models\tau_{p,n,m}&\iff\Tf(p,n;A)\ge m,\\
A\models\delta_{p,n,m}&\iff\Dd(p,n;A)\ge m,\\
A\models\upsilon_{p,n,m}&\iff\Uu(p,n;A)\ge m.
\end{align*}
In particular, elementarily equivalent groups have the same level invariants.
\end{lemma}

\begin{proof}
The sentence $\tau_{p,n,m}$ says that there are elements $p^nx_1,\dots,p^nx_m$ of $p^nA$ which are linearly independent modulo $p^{n+1}A$. The elements of $(p^nA)[p]$ are exactly the elements $p^nx$ with $p^{n+1}x=0$, so $\delta_{p,n,m}$ says that $(p^nA)[p]$ contains $m$ linearly independent elements. Finally, an element of $(p^nA)[p]$ belongs to $(p^{n+1}A)[p]$ if and only if it belongs to $p^{n+1}A$, so $\upsilon_{p,n,m}$ says that $(p^nA)[p]$ contains $m$ elements which are linearly independent modulo $(p^{n+1}A)[p]$.
\end{proof}

\begin{lemma}\label{lem:blocks}
The level invariants have the following properties.
\begin{enumerate}[label=\textup{(\roman*)}]
\item Each level invariant is additive on direct sums: if $A=\bigoplus_{j\in J}A_j$, then $\Tf(p,n;A)=\sum_{j\in J}\Tf(p,n;A_j)$, and similarly for $\Uu$ and $\Dd$.
\item Let $q$ be a prime and $n\in\omega$. For $m\ge1$ the group $\Z(p^m)$ has $\Uu(q,n)=1$ if $q=p$ and $n=m-1$, and $\Uu(q,n)=0$ otherwise; it has $\Tf(q,n)=\Dd(q,n)=1$ if $q=p$ and $n<m$, and $\Tf(q,n)=\Dd(q,n)=0$ otherwise.
\item The group $\Zpinf{p}$ has $\Dd(q,n)=1$ if $q=p$ and $\Dd(q,n)=0$ otherwise; its invariants $\Uu(q,n)$ and $\Tf(q,n)$ are zero.
\item If $R$ is a torsion-free group, then $\Uu(q,n;R)=\Dd(q,n;R)=0$ and $\Tf(q,n;R)=\dim R/qR$. In particular, $\Tf(q,n;\Z)=1$; $\Tf(q,n;\Q)=0$; $\Tf(q,n;\loc{p})$ is $1$ if $q=p$ and $0$ otherwise; and $\Tf(q,n;\Z[1/N])$ is $0$ if $q$ divides $N$ and $1$ otherwise.
\end{enumerate}
\end{lemma}

\begin{proof}
(i) holds because the passage from $A$ to $p^nA$, to $A[p]$ and to quotients commutes with direct sums. (ii) and (iii) are verified directly. (iv) If $R$ is torsion-free, then $R[q]=0$, and multiplication by $q^n$ is an isomorphism of $R$ onto $q^nR$ which maps $qR$ onto $q^{n+1}R$; hence $q^nR/q^{n+1}R\cong R/qR$. If $q$ divides $N$, then $q$ is invertible in the ring $\Z[1/N]$ and $q\Z[1/N]=\Z[1/N]$. If $q$ does not divide $N$, then $q\Z[1/N]\cap\Z=q\Z$ and $\Z+q\Z[1/N]=\Z[1/N]$, because $N$ is invertible modulo $q$; so $\Z[1/N]/q\Z[1/N]\cong\Z/q\Z$. The remaining cases are similar.
\end{proof}

\subsection{Ultraproducts and limits}
Let $(A_i)_{i\in I}$ be a family of groups and $\cU$ an ultrafilter on $I$. For a family $(x_i)_{i\in I}$ of elements of $\ob$ we denote by $\lim_{\cU}x_i$ the unique $x\in\ob$ such that for every $m\in\omega$
\[
x\ge m\iff\{i\in I: x_i\ge m\}\in\cU .
\]
Clearly, $\lim_\cU$ is monotone and additive: if $x_i\le y_i$ for all $i$, then $\lim_\cU x_i\le\lim_\cU y_i$, and $\lim_\cU(x_i+y_i)=\lim_\cU x_i+\lim_\cU y_i$. If $I$ is the set of positive integers, $\cU$ is non-principal and the sequence $(x_i)$ converges to $x$, then $\lim_\cU x_i=x$. The next statement is immediate from Lemma~\ref{lem:sent} and the theorem of \L o\'s \cite{CK}; it expresses the well-known fact that the invariants of a limit are the limits of the invariants (cf.\ \cite{PS19,PS20}). We stress that it concerns the level invariants, with $p$ and $n$ fixed: the Szmielew invariants $\Tf(p;\cdot)$ and $\Dd(p;\cdot)$ are minima over the levels, and taking minima does not commute with ultralimits in general (see Remark~\ref{rem:literature}).

\begin{lemma}\label{lem:ultra}
Let $A^{*}=\prod_{i\in I}A_i/\cU$. Then for all $p\in\PP$ and $n\in\omega$
\begin{gather*}
\Uu(p,n;A^{*})=\lim_\cU\Uu(p,n;A_i),\\
\Tf(p,n;A^{*})=\lim_\cU\Tf(p,n;A_i),\qquad
\Dd(p,n;A^{*})=\lim_\cU\Dd(p,n;A_i).
\end{gather*}
Moreover, $A^{*}$ is bounded if and only if there is $m\ge1$ such that $\{i\in I: mA_i=0\}\in\cU$.
\end{lemma}

\begin{definition}\label{def:pseudo}
Let $\cK$ be a class of groups. A group $A$ is \emph{pseudo-$\cK$} if $A\equiv\prod_{i\in I}A_i/\cU$ for some family $(A_i)_{i\in I}$ of groups from $\cK$ and some ultrafilter $\cU$ on $I$. A sequence $(A_i)_{i\ge1}$ of groups \emph{converges} to a group $A$, in symbols $A_i\to A$, if every sentence true in $A$ is true in $A_i$ for all but finitely many $i$.
\end{definition}

If $\cK$ is the class of all groups with a property $P$, we also say ``pseudo-$P$''; thus we speak of pseudofinite, pseudo-finitely generated, pseudo-Artinian and pseudo-minimax groups.

\begin{lemma}\label{lem:pseudo}
Let $\cK$ be a class of groups and $A$ a group. The following are equivalent.
\begin{enumerate}[label=\textup{(\arabic*)}]
\item $A$ is pseudo-$\cK$.
\item Every sentence true in $A$ is true in some member of $\cK$; that is, $A$ is a model of the theory $\Th(\cK)$ of the class $\cK$.
\item There is a sequence $(A_i)_{i\ge1}$ of groups from $\cK$ with $A_i\to A$.
\end{enumerate}
Moreover, $A_i\to A$ if and only if $A\equiv\prod_{i\ge1}A_i/\cU$ for every non-principal ultrafilter $\cU$ on the set of positive integers.
\end{lemma}

\begin{proof}
(1)$\Rightarrow$(2) follows from the theorem of \L o\'s. (2)$\Rightarrow$(3): the language is countable, so let $\sigma_1,\sigma_2,\dots$ enumerate the sentences true in $A$, and choose $A_i\in\cK$ satisfying $\sigma_1\wedge\dots\wedge\sigma_i$. For the last assertion, if $A_i\to A$ and $\cU$ is non-principal, then every sentence true in $A$ is true in $\prod A_i/\cU$, and $\prod A_i/\cU\equiv A$ because $\Th(A)$ is complete; conversely, if a sentence true in $A$ fails in $A_i$ for infinitely many $i$, then it fails in $\prod A_i/\cU$ for any non-principal ultrafilter $\cU$ containing the set of these $i$. In particular, (3)$\Rightarrow$(1).
\end{proof}

We shall freely use the following consequences of Lemma~\ref{lem:pseudo}: every group from $\cK$ is pseudo-$\cK$; if every member of a class $\cK'$ is pseudo-$\cK$, then every pseudo-$\cK'$ group is pseudo-$\cK$; and a finite group is pseudo-$\cK$ if and only if it is isomorphic to a member of $\cK$, because a finite group is determined up to isomorphism by a single sentence.

\begin{lemma}\label{lem:conv}
Let $A$ and $A_i$, $i\ge1$, be groups. Then $A_i\to A$ if and only if the following two conditions hold.
\begin{enumerate}[label=\textup{(\alph*)}]
\item For all $p\in\PP$ and $n\in\omega$ the sequences $\Uu(p,n;A_i)$, $\Tf(p,n;A_i)$, $\Dd(p,n;A_i)$ converge in $\ob$ to $\Uu(p,n;A)$, $\Tf(p,n;A)$, $\Dd(p,n;A)$, respectively.
\item Either $mA=0$ for some $m\ge1$ such that $mA_i=0$ for all but finitely many $i$, or $A$ is unbounded and for every $m\ge1$ we have $mA_i\ne0$ for all but finitely many $i$.
\end{enumerate}
Consequently, if $A_i\to A$ and $B_i\to B$, then $A_i\oplus B_i\to A\oplus B$. In particular, if $A\equiv A'$ and $B\equiv B'$, then $A\oplus B\equiv A'\oplus B'$.
\end{lemma}

\begin{proof}
If $A_i\to A$, then (a) and (b) follow by applying the definition of convergence to the sentences of Lemma~\ref{lem:sent}, to the sentences $\forall x\,(mx=0)$ and to their negations. Conversely, assume (a) and (b), and let $\cU$ be a non-principal ultrafilter on the set of positive integers. By Lemma~\ref{lem:ultra} the group $A^{*}=\prod A_i/\cU$ has the same level invariants as $A$, hence the same Szmielew invariants, and $A^{*}$ is bounded if and only if $A$ is. By Theorem~\ref{thm:Szm}, $A^{*}\equiv A$, and $A_i\to A$ by Lemma~\ref{lem:pseudo}. The assertion on direct sums follows from the first one and Lemma~\ref{lem:blocks}(i); applied to constant sequences, it gives the assertion on elementary equivalence.
\end{proof}

\subsection{Classes of groups}
A group is finitely generated if and only if it satisfies the maximal condition on subgroups, and if and only if it is isomorphic to $\Z^{k}\oplus F$ for some $k\in\omega$ and some finite group $F$; the number $k=\rk(A)$ is the rank of $A$. A group satisfies the minimal condition on subgroups, that is, it is \emph{Artinian}, if and only if it is a direct sum of finitely many quasicyclic groups and a finite group \cite[\S25]{Fuchs}. A group is \emph{minimax} if it has a finite series each of whose factors satisfies the maximal or the minimal condition \cite{Baer,Rob,LR}. An abelian group $A$ is minimax if and only if it has a finitely generated subgroup $B$ such that $A/B$ is Artinian. Indeed, groups with such a subgroup are obviously minimax, the class of these groups contains all finitely generated and all Artinian groups, and it is closed under extensions: if $C\le A$, $B_1$ is a finitely generated subgroup of $C$ with $C/B_1$ Artinian, and $B_2/C$ is a finitely generated subgroup of $A/C$ with $A/B_2$ Artinian, choose a finitely generated $B_3$ with $B_3+C=B_2$ and put $B=B_1+B_3$; then $(B+C)/B$ is a homomorphic image of $C/B_1$ and $A/(B+C)=A/B_2$, so $A/B$ is Artinian.

For example, $\Z[1/N]$ is minimax, since $\Z[1/N]/\Z\cong\bigoplus_{q\mid N}\Zpinf{q}$, whereas $\Q$ and $\loc{p}$ are not minimax. We denote by $\Kfin$, $\Kfg$, $\Kart$ and $\Kmm$ the classes of all finite, finitely generated, Artinian and minimax groups, by $\Kfg\oplus\Kart$ the class of all groups $G\oplus C$ with $G\in\Kfg$ and $C\in\Kart$, by $\Kft$ the class of all groups whose torsion subgroup is finite, and by $\Kz$ the class of all finite direct sums of groups of the forms $\Z(p^n)$ with $n\ge1$, $\Zpinf{p}$, and $\Z[1/N]$ with $N\ge1$. Thus $\Kfin=\Kfg\cap\Kart$, $\Kfg\subseteq\Kft$, and, up to isomorphism, $\Kfg\cup\Kart\subseteq\Kfg\oplus\Kart\subseteq\Kz\subseteq\Kmm$.

\section{Minimax groups}\label{sec:mm}

For $i\ge1$ and a prime $p\le i$ let $N_{i,p}$ be the product of all primes $r\le i$ with $r\ne p$, and let $N_i$ be the product of all primes $r\le i$. A \emph{code} is a tuple $\dd=(u,a,b,c,k,\varepsilon)$, where $u=(u_{p,n})_{p\in\PP,n\in\omega}$, $a=(a_p)_{p\in\PP}$, $b=(b_p)_{p\in\PP}$ and $c=(c_p)_{p\in\PP}$ are families of elements of $\ob$, $k\in\ob$ and $\varepsilon\in\{0,1\}$. With a code $\dd$ we associate the groups
\begin{multline}\label{eq:Ai}
A_i(\dd)=\Z^{k\wedge i}\oplus\Z(q_i)^{\varepsilon}\oplus{}\\
\bigoplus_{p\le i}\Bigl[\,\bigoplus_{n=1}^{i}\Z(p^n)^{u_{p,n-1}\wedge i}\oplus\Z(p^i)^{a_p\wedge i}\oplus\Zpinf{p}^{\,b_p\wedge i}\oplus\Z[1/N_{i,p}]^{c_p\wedge i}\Bigr],\qquad i\ge1 .
\end{multline}
Here $x\wedge i=\min\{x,i\}$ for $x\in\ob$, as in Section~\ref{sec:prel}: thus $x\wedge i=x$ if $x\le i$, and $x\wedge i=i$ if $x>i$, in particular if $x=\infty$. Hence all the exponents $k\wedge i$, $u_{p,n-1}\wedge i$, $a_p\wedge i$, $b_p\wedge i$ and $c_p\wedge i$ in \eqref{eq:Ai} are integers between $0$ and $i$. For a group $G$ and an integer $e\ge0$ the symbol $G^{e}$ denotes the direct sum of $e$ copies of $G$, so that $G^{0}$ is the trivial group. For instance, $\Z^{k\wedge i}$ is the free abelian group of rank $\min\{k,i\}$; $\Z(p^n)^{u_{p,n-1}\wedge i}$ is the direct sum of $\min\{u_{p,n-1},i\}$ cyclic groups of order $p^n$; and $\Z(q_i)^{\varepsilon}$ is $\Z(q_i)$ if $\varepsilon=1$ and is trivial if $\varepsilon=0$. The outer direct sum in \eqref{eq:Ai} is taken over all primes $p\le i$. The truncation at $i$ is needed because the entries of a code may be infinite, whereas $A_i(\dd)$ has to be a finite direct sum; for every $x\in\ob$ the sequence $(x\wedge i)_{i\ge1}$ is non-decreasing and converges to $x$. Thus each $A_i(\dd)$ is a finite direct sum of groups of the forms $\Z(p^n)$, $\Zpinf{p}$ and $\Z[1/N]$, that is, $A_i(\dd)\in\Kz$.

For example, let $k=2$ and $u_{2,0}=\infty$, and let all other entries of $\dd$ be zero. Then $A_1(\dd)=\Z$ and $A_i(\dd)=\Z^{2}\oplus\Z(2)^{i}$ for $i\ge2$; by Lemma~\ref{lem:real}(ii) below these groups converge to $\Z^{2}\oplus\Z(2)^{(\omega)}$.

For a group $A$ we let $\varepsilon_A=1$ if $A$ is unbounded and $\Tf(p;A)=\Dd(p;A)=0$ for all primes $p$, and $\varepsilon_A=0$ otherwise. If $k=0$ and $b_p=c_p=0$ for all $p$, then the groups $A_i(\dd)$ are finite; this case leads to the criterion of pseudofiniteness of abelian groups stated in \cite[Theorem~1]{FM}, see Theorem~\ref{thm:fg} and Remark~\ref{rem:literature}.

\begin{lemma}[Realization Lemma]\label{lem:real}
Let $\dd=(u,a,b,c,k,\varepsilon)$ be a code and $A_i=A_i(\dd)$.
\begin{enumerate}[label=\textup{(\roman*)}]
\item For all $p\in\PP$, $n\in\omega$ and all $i>\max\{p,n+1\}$ with $q_i\ne p$,
\begin{align}
\Uu(p,n;A_i)&=u_{p,n}\wedge i,\label{eq:rU}\\
\Tf(p,n;A_i)&=(k\wedge i)+(a_p\wedge i)+(c_p\wedge i)+\sum_{m=n}^{i-1}(u_{p,m}\wedge i),\label{eq:rT}\\
\Dd(p,n;A_i)&=(a_p\wedge i)+(b_p\wedge i)+\sum_{m=n}^{i-1}(u_{p,m}\wedge i).\label{eq:rD}
\end{align}
\item Let $A$ be a group such that $\varepsilon=\varepsilon_A$ and, for all $p\in\PP$ and $n\in\omega$,
\begin{equation}\label{eq:match}
u_{p,n}=\Uu(p,n;A),\qquad k+a_p+c_p=\Tf(p;A),\qquad a_p+b_p=\Dd(p;A).
\end{equation}
Then $A_i(\dd)\to A$.
\end{enumerate}
\end{lemma}

\begin{proof}
(i) Fix $p$, $n$ and $i$ as in the statement. We compute the level invariants of $A_i$ summand by summand, using Lemma~\ref{lem:blocks}. The summand $\Z(q_i)$ and the summands $\Z(r^m)$, $\Z(r^i)$, $\Zpinf{r}$ with $r\ne p$ contribute nothing. The summand $\Z^{k\wedge i}$ contributes $k\wedge i$ to $\Tf$. A summand $\Z[1/N_{i,r}]$ contributes $1$ to $\Tf$ if $p$ does not divide $N_{i,r}$ and nothing otherwise; since $p\le i$, this happens exactly when $r=p$. A summand $\Z(p^m)$ with $1\le m\le i$ contributes $1$ to $\Uu$ if $m=n+1$, and $1$ to both $\Tf$ and $\Dd$ if $m>n$. A summand $\Z(p^i)$ contributes $1$ to $\Tf$ and to $\Dd$ and, since $n<i-1$, nothing to $\Uu$. Finally, a summand $\Zpinf{p}$ contributes $1$ to $\Dd$ only. Summing up, we obtain \eqref{eq:rU}--\eqref{eq:rD}.

(ii) The right-hand sides of \eqref{eq:rU}--\eqref{eq:rD} are non-decreasing in $i$ and converge in $\ob$ to
\[
u_{p,n},\qquad k+a_p+c_p+\sum_{m\ge n}u_{p,m},\qquad a_p+b_p+\sum_{m\ge n}u_{p,m},
\]
which by \eqref{eq:match} and Lemma~\ref{lem:rec}(ii) are equal to $\Uu(p,n;A)$, $\Tf(p,n;A)$ and $\Dd(p,n;A)$. As \eqref{eq:rU}--\eqref{eq:rD} hold for all but finitely many $i$, condition (a) of Lemma~\ref{lem:conv} is satisfied, and it remains to verify condition (b).

Suppose first that $mA=0$ for some $m\ge1$. For every prime $p$ write $m=p^em'$ with $p\nmid m'$; then multiplication by $p$ is an automorphism of $p^eA$, so $\Tf(p;A)=\Dd(p;A)=0$. Hence $\varepsilon=\varepsilon_A=0$ and, by \eqref{eq:match}, $k=0$ and $a_p=b_p=c_p=0$ for all $p$. Moreover, if $u_{p,n}=\Uu(p,n;A)\ne0$, then $A$ has an element of order $p^{n+1}$, so $p^{n+1}$ divides $m$. Therefore $A_i$ is a direct sum of groups $\Z(p^n)$ with $p^n$ dividing $m$, and $mA_i=0$ for all $i$.

Now let $A$ be unbounded. If $\varepsilon=1$, then $\Z(q_i)$ is a summand of $A_i$ for every $i$. Otherwise $\Tf(p;A)\ne0$ or $\Dd(p;A)\ne0$ for some $p$, so by \eqref{eq:match} either $k\ne0$ or one of $a_p$, $b_p$, $c_p$ is non-zero, and then for all $i\ge p$ one of the groups $\Z$, $\Z(p^i)$, $\Zpinf{p}$, $\Z[1/N_{i,p}]$ is a summand of $A_i$. In each case, for every $m\ge1$ we have $mA_i\ne0$ for all but finitely many $i$.
\end{proof}

\begin{theorem}\label{thm:mm}
Let $A$ be an abelian group and, for $i\ge1$, let
\[
A_i=\Z(q_i)^{\varepsilon_A}\oplus\bigoplus_{p\le i}\Bigl[\,\bigoplus_{n=1}^{i}\Z(p^n)^{\Uu(p,n-1;A)\wedge i}\oplus\Zpinf{p}^{\,\Dd(p;A)\wedge i}\oplus\Z[1/N_{i,p}]^{\Tf(p;A)\wedge i}\Bigr],
\]
where $x\wedge i=\min\{x,i\}$ as in \eqref{eq:Ai}. Then $A_i\in\Kz$ and $A_i\to A$. In particular, every abelian group is pseudo-minimax, and $A\equiv\prod_{i\ge1}A_i/\cU$ for every non-principal ultrafilter $\cU$ on the set of positive integers.
\end{theorem}

\begin{proof}
Apply Lemma~\ref{lem:real}(ii) to the code with $u_{p,n}=\Uu(p,n;A)$, $a_p=0$, $b_p=\Dd(p;A)$, $c_p=\Tf(p;A)$, $k=0$ and $\varepsilon=\varepsilon_A$; the last assertion follows from Lemma~\ref{lem:pseudo}.
\end{proof}

Theorem~\ref{thm:intro-mm} is contained in Theorem~\ref{thm:mm}. By Lemma~\ref{lem:pseudo}, Theorem~\ref{thm:mm} can be restated as follows; this contains Corollary~\ref{cor:intro-mm}.

\begin{corollary}\label{cor:theories}
The theory of all abelian groups coincides with the theory of the class $\Kmm$ of minimax abelian groups and with the theory of the class $\Kz$.
\end{corollary}

\begin{example}\label{ex:limits}
(1) For $A=\loc{p}$ we have $\Tf(p;A)=1$, and all other invariants vanish. Theorem~\ref{thm:mm} gives $\Z[1/N_{i,p}]\to\loc{p}$. The same sequence converges to the group of $p$-adic integers, which is elementarily equivalent to $\loc{p}$.

(2) For $A=\Q$ all invariants vanish and $\varepsilon_A=1$, so $\Z(q_i)\to\Q$; compare \cite{PS20}. By Lemma~\ref{lem:conv} we also have $\Z[1/N_i]\to\Q$.

(3) Approximating sequences are far from unique. The group $\Z$ is minimax itself, while Theorem~\ref{thm:mm} represents it as the limit of the groups $\bigoplus_{p\le i}\Z[1/N_{i,p}]$, whose ranks tend to infinity.
\end{example}

\begin{remark}\label{rem:blocks}
In \eqref{eq:Ai} the group $\Z[1/N_{i,p}]$ can be replaced by any torsion-free group $R_{i,p}$ such that $\dim R_{i,p}/pR_{i,p}=1$ and $rR_{i,p}=R_{i,p}$ for all primes $r\le i$, $r\ne p$; the proof of Lemma~\ref{lem:real} does not change. For instance, one can take $R_{i,p}=\loc{p}$. With this choice the groups $A_i$ of Theorem~\ref{thm:mm} are finite direct sums of the groups $\Z(p^n)$, $\Zpinf{p}$ and $\loc{p}$ from Szmielew's canonical forms, and they need not be minimax.
\end{remark}

The following criterion shows what is needed from a class $\cK$ in order that all abelian groups be pseudo-$\cK$.

\begin{proposition}\label{prop:dense}
Let $\cK$ be a class of abelian groups which contains the trivial group and is closed under isomorphism and under finite direct sums. Then every abelian group is pseudo-$\cK$ if and only if
\begin{enumerate}[label=\textup{(\roman*)}]
\item $\Z(p^n)\in\cK$ for all primes $p$ and all $n\ge1$, and
\item the groups $\Zpinf{p}$ and $\loc{p}$ are pseudo-$\cK$ for all primes $p$.
\end{enumerate}
\end{proposition}

\begin{proof}
Necessity is clear, because a finite pseudo-$\cK$ group is isomorphic to a member of $\cK$. For sufficiency, let $\cK^{*}$ be the class of all pseudo-$\cK$ groups. By Lemma~\ref{lem:pseudo} and the assertion of Lemma~\ref{lem:conv} on direct sums, the class $\cK^{*}$ is closed under finite direct sums. By (i) and (ii) it contains all finite direct sums of the groups $\Z(p^n)$, $\Zpinf{p}$ and $\loc{p}$. By Theorem~\ref{thm:mm} in the form of Remark~\ref{rem:blocks}, every abelian group is pseudo-$\cK^{*}$, and therefore pseudo-$\cK$.
\end{proof}

We now turn to the question in what sense the class of minimax groups is the smallest possible one.

\begin{remark}\label{rem:notmin}
The class $\Kz$ is not the smallest class for which Theorem~\ref{thm:mm} holds. For $i\ge3$ all the numbers $N_{i,p}$ with $p\le i$ are greater than $1$, so the groups $A_i$ with $i\ge3$ are finite direct sums of groups $\Z(p^n)$, $\Zpinf{p}$ and $\Z[1/N]$ with $N>1$. The class of all such direct sums is properly contained in $\Kz$. Indeed, it contains no group isomorphic to $\Z$, because every non-zero torsion-free group in this class has a non-zero element which is divisible by all powers of some prime.
\end{remark}

Thus a least class approximating all abelian groups can only be expected under additional closure conditions. The next proposition contains Theorem~\ref{thm:intro-min}.

\begin{proposition}\label{prop:min}
Let $\cK$ be a class of abelian groups which is closed under isomorphism and under subgroups. Then every abelian group is pseudo-$\cK$ if and only if $\Kmm\subseteq\cK$. In particular, among the classes $\cK$ of abelian groups which are closed under isomorphism and under subgroups and for which every abelian group is pseudo-$\cK$, the class $\Kmm$ is the least one.
\end{proposition}

\begin{proof}
If $\Kmm\subseteq\cK$, then every abelian group is pseudo-$\cK$ by Theorem~\ref{thm:mm}. The class $\Kmm$ is closed under subgroups: if $B$ is a finitely generated subgroup of $A$ with $A/B$ Artinian and $H\le A$, then $H\cap B$ is finitely generated and $H/(H\cap B)\cong(H+B)/B$ is Artinian. So the last assertion follows from the first one.

Conversely, assume that every abelian group is pseudo-$\cK$, and let $A$ be a minimax group. We shall find a sentence $\sigma$ which has an abelian model and is such that $A$ embeds into every abelian group satisfying $\sigma$. Then, by Lemma~\ref{lem:pseudo}, $\sigma$ holds in some member $G$ of $\cK$, the group $A$ is isomorphic to a subgroup of $G$, and therefore $A\in\cK$.

\emph{Step 1.} Let $B'$ be a finitely generated subgroup of $A$ with $A/B'$ Artinian, and let $B\cong\Z^{r}$ be a free subgroup of finite index in $B'$. Then $A/B$ is Artinian. Since every cyclic $p$-group embeds into $\Zpinf{p}$, there are a finite set $S$ of primes, numbers $d_p\in\omega$ and an embedding $\beta$ of $A/B$ into the group $D=\bigoplus_{p\in S}\Zpinf{p}^{\,d_p}$. Let $N$ be the product of the primes in $S$, so that $N=1$ if $S$ is empty. As $A/B$ is a torsion group, the inclusion $B\cong\Z^{r}\subseteq\Q^{r}$ extends uniquely to a homomorphism $\alpha\colon A\to\Q^{r}$, and the kernel of $\alpha$ is the torsion subgroup of $A$. For every $a\in A$ some power of $N$ maps $a$ into $B$, hence $\alpha(A)\subseteq\Z[1/N]^{r}$. The homomorphism $a\mapsto(\alpha(a),\beta(a+B))$ of $A$ into the group $C=\Z[1/N]^{r}\oplus D$ is injective, since its kernel is contained both in $B$ and in the torsion subgroup of $A$.

\emph{Step 2.} Fix a prime $\ell\notin S$, and let $\sigma$ be the conjunction of the sentences
\[
\forall y\,\exists x\,(Nx=y),\qquad \forall x\,(\ell x=0\rightarrow x=0),\qquad \tau_{\ell,0,r},\qquad \delta_{p,0,d_p}\quad(p\in S).
\]
By Lemma~\ref{lem:sent}, a group $G$ satisfies $\sigma$ if and only if $NG=G$, $G[\ell]=0$, $\dim G/\ell G\ge r$ and $\dim G[p]\ge d_p$ for all $p\in S$. The group $C$ satisfies $\sigma$. Let $G$ be an arbitrary abelian group satisfying $\sigma$.

Choose elements $x_1,\dots,x_r\in G$ which are linearly independent modulo $\ell G$. They are independent over $\Z$: in a non-trivial relation $\sum_jc_jx_j=0$ we can cancel the greatest power of $\ell$ dividing all the coefficients, because $G$ has no elements of order $\ell$, and then reduce the relation modulo $\ell G$. Using $NG=G$, choose elements $x_j^{(t)}\in G$, $t\in\omega$, with $x_j^{(0)}=x_j$ and $Nx_j^{(t+1)}=x_j^{(t)}$. For each $t$ the elements $x_1^{(t)},\dots,x_r^{(t)}$ are independent over $\Z$, since a relation between them, multiplied by $N^{t}$, is a relation between $x_1,\dots,x_r$. So they freely generate a group $F_t$, and $F_t\subseteq F_{t+1}$, the inclusion being multiplication by $N$ with respect to the chosen bases. Therefore $\bigcup_{t}F_t\cong\Z[1/N]^{r}$.

Now let $p\in S$. Choose linearly independent elements $y_1,\dots,y_{d_p}\in G[p]$ and, using $pG=G$, elements $y_j^{(t)}\in G$ with $y_j^{(0)}=y_j$ and $py_j^{(t+1)}=y_j^{(t)}$. These chains define a homomorphism of $\Zpinf{p}^{\,d_p}$ into $G$ which is injective on the elements of order $p$. Its kernel is a $p$-group without elements of order $p$, so it is trivial. The images of these homomorphisms for different $p\in S$ are primary groups for different primes, so their sum is direct; this sum is a torsion group, and it meets the torsion-free group $\bigcup_tF_t$ trivially. Thus $G$ has a subgroup isomorphic to $C$, and $A$ embeds into $G$.
\end{proof}

\begin{corollary}\label{cor:forced}
An abelian group $A$ is minimax if and only if there is a sentence $\sigma$ which has an abelian model and is such that $A$ embeds into every abelian group satisfying $\sigma$.
\end{corollary}

\begin{proof}
For a minimax group $A$ such a sentence was constructed in the proof of Proposition~\ref{prop:min}. Conversely, let $\sigma$ be such a sentence for $A$. By Theorem~\ref{thm:mm} and Lemma~\ref{lem:pseudo}, $\sigma$ holds in some minimax group $G$. Since $A$ embeds into $G$ and $\Kmm$ is closed under subgroups, $A$ is minimax.
\end{proof}

\section{Finitely generated groups}\label{sec:fg}

In this section the property $P$ is ``to be a finitely generated abelian group''. The starting point is the following observation.

\begin{lemma}\label{lem:index}
Let $p$ be a prime and $n\in\omega$.
\begin{enumerate}[label=\textup{(\roman*)}]
\item If $A$ is a finite group, then $\Tf(p,n;A)=\Dd(p,n;A)$.
\item If $A$ is a finitely generated group, then $\Tf(p,n;A)=\Dd(p,n;A)+\rk(A)$.
\end{enumerate}
\end{lemma}

\begin{proof}
(i) Let $B=p^nA$. The kernel and the cokernel of multiplication by $p$ on the finite group $B$ have the same order, that is, $|B[p]|=|B/pB|$. (ii) Write $A\cong\Z^{k}\oplus F$ with $F$ finite and $k=\rk(A)$, and apply (i) and Lemma~\ref{lem:blocks}.
\end{proof}

\begin{theorem}\label{thm:fg}
Let $A$ be an abelian group and $k\in\ob$. The following conditions are equivalent.
\begin{enumerate}[label=\textup{(\arabic*)}]
\item $A\equiv\prod_{i\in I}A_i/\cU$ for some family $(A_i)_{i\in I}$ of finitely generated abelian groups and some ultrafilter $\cU$ on $I$ such that $\lim_\cU\rk(A_i)=k$.
\item $\Tf(p,n;A)=\Dd(p,n;A)+k$ for all $p\in\PP$ and $n\in\omega$.
\item $\Tf(p;A)=\Dd(p;A)+k$ for all $p\in\PP$.
\item $\Z^{k\wedge i}\oplus F_i\to A$, where $F_i$ is the finite group
\[
F_i=\Z(q_i)^{\varepsilon_A}\oplus\bigoplus_{p\le i}\Bigl[\,\bigoplus_{n=1}^{i}\Z(p^n)^{\Uu(p,n-1;A)\wedge i}\oplus\Z(p^i)^{\Dd(p;A)\wedge i}\Bigr]
\]
and $x\wedge i=\min\{x,i\}$ as in \eqref{eq:Ai}.
\end{enumerate}
In particular, $A$ is pseudo-finitely generated if and only if there is $k\in\ob$ such that
\begin{equation}\label{eq:fg}
\Tf(p;A)=\Dd(p;A)+k\quad\text{for every prime }p,
\end{equation}
and $A$ is pseudofinite if and only if $\Tf(p;A)=\Dd(p;A)$ for every prime $p$.
\end{theorem}

\begin{proof}
(1)$\Rightarrow$(2). By Lemma~\ref{lem:index}(ii), $\Tf(p,n;A_i)=\Dd(p,n;A_i)+\rk(A_i)$ for all $i\in I$. Passing to the limit along $\cU$ and using Lemma~\ref{lem:ultra}, we see that (2) holds for $\prod_{i\in I}A_i/\cU$, hence for $A$ by Lemma~\ref{lem:sent}.

(2)$\Rightarrow$(3) is obtained by taking the minimum over $n$.

(3)$\Rightarrow$(4). Apply Lemma~\ref{lem:real}(ii) to the code with $u_{p,n}=\Uu(p,n;A)$, $a_p=\Dd(p;A)$, $b_p=c_p=0$, the given $k$ and $\varepsilon=\varepsilon_A$; condition \eqref{eq:match} is exactly (3).

(4)$\Rightarrow$(1). The groups $\Z^{k\wedge i}\oplus F_i$ are finitely generated of rank $k\wedge i$, and $k\wedge i$ converges to $k$; take any non-principal ultrafilter on the set of positive integers and apply Lemma~\ref{lem:pseudo}.

If $A$ is pseudo-finitely generated, then (1) holds with $k=\lim_\cU\rk(A_i)$. If $A$ is pseudofinite, then (1) holds with $k=0$. Conversely, if (3) holds with $k=0$, then the groups in (4) are finite.
\end{proof}

\begin{remark}\label{rem:literature}
The case $k=0$ of Theorem~\ref{thm:fg} is the criterion of pseudofiniteness of abelian groups: $\Tf(p;A)=\Dd(p;A)$ for all primes $p$. In this form it is stated in \cite[Theorem~1]{FM}. The models of the elementary theory of finite abelian groups were characterized already by Basarab \cite{Bas75}; see also \cite[\S3]{HR}. In \cite[Theorem~4.2 and Corollary~4.3]{PS19} and \cite[Theorem~2.3]{PS20}, where the invariants $\Dd(p;A)$ and $\Tf(p;A)$ are denoted by $\beta_p$ and $\gamma_p$, it is required in addition that all non-zero values of $\beta_p$ and $\gamma_p$ be infinite. This restriction is too strong. Indeed, $\Z(p^i)\to\Zpinf{p}\oplus\loc{p}$ by Lemmas~\ref{lem:blocks} and~\ref{lem:conv} (see also \cite[Remark~3.5]{CW}), and for the limit group $\beta_p=\gamma_p=1$. The point is that the level invariants commute with ultralimits by Lemma~\ref{lem:ultra}, whereas taking the minimum over the levels need not do so: for $A_i=\Z(p^i)$ and every non-principal ultrafilter $\cU$ on the set of positive integers we have
\[
\min_n\lim_\cU\Dd(p,n;A_i)=1,\qquad \lim_\cU\min_n\Dd(p,n;A_i)=0 .
\]
For the class of finite cyclic groups a criterion of the same kind, namely $|A[p]|=|A/pA|\le p$ for all primes $p$, is given in \cite[Proposition~B.1]{dE}.
\end{remark}

By Lemma~\ref{lem:index}, for a finitely generated group the number $k$ in \eqref{eq:fg} is the rank. Theorem~\ref{thm:intro-fg} is the combination of Theorem~\ref{thm:fg} with the following corollary. It shows that, up to elementary equivalence, pseudo-finitely generated groups are built in the same way as finitely generated ones, with ``finite'' replaced by ``pseudofinite''.

\begin{corollary}\label{cor:structure}
An abelian group $A$ is pseudo-finitely generated if and only if $A\equiv\Z^{(\kappa)}\oplus B$ for some cardinal $\kappa\le\omega$ and some pseudofinite abelian group $B$.
\end{corollary}

\begin{proof}
Let $A$ be pseudo-finitely generated. By Lemma~\ref{lem:pseudo} there are finitely generated groups $A_i$, $i\ge1$, with $A_i\to A$. Write $A_i=\Z^{r_i}\oplus F_i$ with $F_i$ finite, and fix a non-principal ultrafilter $\cU$ on the set of positive integers. Since ultraproducts commute with finite direct sums,
\[
A\equiv\prod_{i\ge1}A_i/\cU\cong\prod_{i\ge1}\Z^{r_i}/\cU\oplus\prod_{i\ge1}F_i/\cU .
\]
The group $B=\prod F_i/\cU$ is pseudofinite. The group $\prod\Z^{r_i}/\cU$ is torsion-free, and by Lemmas~\ref{lem:blocks}(iv) and~\ref{lem:ultra} all its invariants $\Tf(p,n)$ are equal to $k=\lim_\cU r_i$. By Theorem~\ref{thm:Szm} it is elementarily equivalent to $\Z^{(\kappa)}$, where $\kappa=k$ if $k$ is finite and $\kappa=\omega$ if $k=\infty$; note that both groups are trivial if $k=0$ and unbounded otherwise. Hence $A\equiv\Z^{(\kappa)}\oplus B$ by Lemma~\ref{lem:conv}.

Conversely, let $B$ be pseudofinite and $\kappa\le\omega$; put $k=\kappa$ if $\kappa$ is finite and $k=\infty$ otherwise. By Lemma~\ref{lem:pseudo} there are finite groups $F_i$ with $F_i\to B$, and $\Z^{k\wedge i}\to\Z^{(\kappa)}$ by Lemma~\ref{lem:conv}. Hence $\Z^{k\wedge i}\oplus F_i\to\Z^{(\kappa)}\oplus B$, and every group elementarily equivalent to $\Z^{(\kappa)}\oplus B$ is pseudo-finitely generated.
\end{proof}

\begin{remark}\label{rem:rank}
If $\Dd(p;A)<\infty$ for at least one prime $p$, then the number $k$ in \eqref{eq:fg} is uniquely determined by $A$. If $\Dd(p;A)=\infty$ for all $p$, then \eqref{eq:fg} holds for every $k\in\ob$ as soon as it holds for some $k$; in this case $A$ is pseudofinite and $A\equiv\Z^{(\kappa)}\oplus A$ for every $\kappa\le\omega$. For example, let $B_0=\bigoplus_{p\in\PP}\bigoplus_{n\ge1}\Z(p^n)$. By Lemma~\ref{lem:rec}(iii), for every abelian group $C$ the group $C\oplus B_0$ has $\Tf(p)=\Dd(p)=\infty$ for all $p$ and is therefore pseudofinite. Similarly, $C\oplus\Z^{(\omega)}$ is pseudo-finitely generated for every abelian group $C$, because \eqref{eq:fg} holds for it with $k=\infty$. Thus every abelian group is a direct summand of a pseudofinite group and of a pseudo-finitely generated group, and neither of the two classes is closed under direct summands. That every abelian group is a direct summand of a pseudofinite one was shown by Herzog and Rothmaler \cite[\S3]{HR}; note that here one and the same group $B_0$ serves all groups $C$.
\end{remark}

\begin{corollary}\label{cor:special}
Let $A$ be an abelian group.
\begin{enumerate}[label=\textup{(\roman*)}]
\item If $A$ is torsion-free, then $A$ is pseudo-finitely generated if and only if $\dim A/pA$ does not depend on the prime $p$; equivalently, $A$ is divisible or $A\equiv\Z^{(\kappa)}$ for some $1\le\kappa\le\omega$.
\item If $A$ is a torsion group, then $A$ is pseudo-finitely generated if and only if it is pseudofinite, and if and only if for every prime $p$ either the $p$-component of $A$ is bounded or $\Uu(p,n;A)\ne0$ for infinitely many $n$.
\item If $A$ is divisible, then $A$ is pseudo-finitely generated if and only if it is torsion-free.
\end{enumerate}
\end{corollary}

\begin{proof}
(i) By Lemma~\ref{lem:blocks}(iv), $\Dd(p;A)=0$ and $\Tf(p;A)=\dim A/pA$, so \eqref{eq:fg} says that $\dim A/pA=k$ for all $p$. If $k=0$, then $A$ is divisible. If $k\ge1$, then $A$ and $\Z^{(\kappa)}$, where $\kappa=k$ for finite $k$ and $\kappa=\omega$ for $k=\infty$, are unbounded and have the same Szmielew invariants, so $A\equiv\Z^{(\kappa)}$.

(ii) Let $A_p$ be the $p$-component of $A$; the other primary components are $p$-divisible and have no elements of order $p$, so the level invariants of $A$ at $p$ are those of $A_p$. We claim that $\Tf(p;A)\in\{0,\infty\}$. If $\Uu(p,n;A)=0$ for all $n\ge N$, then the group $p^NA_p$ is divisible by Lemma~\ref{lem:rec}(iv), so $\Tf(p,N;A)=0$ and $\Tf(p;A)=0$. If, on the other hand, $\Uu(p,n;A)\ne0$ for infinitely many $n$, then $\Tf(p;A)=\Dd(p;A)=\infty$ by Lemma~\ref{lem:rec}(iii). This proves the claim.

Now let \eqref{eq:fg} hold for some $k\ge1$. Then $\Tf(p;A)\ge1$, hence $\Tf(p;A)=\infty$ and, by the above, $\Dd(p;A)=\infty$ for all $p$; so $A$ is pseudofinite. This proves the first equivalence. Fix $p$. If $\Uu(p,n;A)\ne0$ for infinitely many $n$, then $\Tf(p;A)=\Dd(p;A)=\infty$. Otherwise $\Tf(p;A)=0$, and $\Dd(p;A)=0$ if and only if $(p^nA_p)[p]=0$ for some $n$, that is, if and only if $p^nA_p=0$ for some $n$. This proves the second equivalence.

(iii) If $A$ is divisible, then $\Tf(p;A)=0$ and $\Dd(p;A)=\dim A[p]$ for all $p$, so \eqref{eq:fg} holds if and only if $k=0$ and $A[p]=0$ for all $p$.
\end{proof}

\begin{example}\label{ex:fg}
Let $p\ne q$ be primes.

(1) The group $\Zpinf{p}$ is not pseudo-finitely generated, by Corollary~\ref{cor:special}(iii). A sentence which holds in all finitely generated groups and fails in $\Zpinf{p}$ was given in the Introduction.

(2) The groups $\loc{p}$ and $\Z[1/p]$ are not pseudo-finitely generated, by Corollary~\ref{cor:special}(i): for $A=\loc{p}$ the group $A/rA$ has order $p$ if $r=p$ and is trivial otherwise, while for $A=\Z[1/p]$ it is trivial if $r=p$ and has order $r$ otherwise. Accordingly, the sentence
\[
\bigl(A[p]=0\ \wedge\ |A/pA|=p\ \wedge\ A[q]=0\bigr)\ \longrightarrow\ |A/qA|=q
\]
holds in every finitely generated abelian group, because its premise forces the rank to be $1$, and it fails in $\loc{p}$. In particular, a minimax group need not be pseudo-finitely generated.

(3) The group $\Z\oplus\Zpinf{p}$ is not pseudo-finitely generated: \eqref{eq:fg} would give $k=0$ at the prime $p$ and $k=1$ at the prime $q$. However, $\Z\oplus\Zpinf{p}\oplus\loc{p}$ is pseudo-finitely generated with $k=1$; indeed, $\Z\oplus\Z(p^i)\to\Z\oplus\Zpinf{p}\oplus\loc{p}$ by Remark~\ref{rem:literature} and Lemma~\ref{lem:conv}.

(4) $\Z^{i}\to\Z^{(\omega)}$, and \eqref{eq:fg} holds for $\Z^{(\omega)}$ with $k=\infty$ only.
\end{example}

Theorem~\ref{thm:fg} yields an explicit axiomatization of the elementary theory of the class of finitely generated abelian groups. Let $\Sigma_{\mathrm{fg}}$ consist of the axioms of abelian groups and of the following sentences, in the notation introduced before Lemma~\ref{lem:sent}:
\begin{enumerate}[label=\textup{(G\arabic*)}]
\item $\delta_{p,n,m}\rightarrow\tau_{p,n,m}$, for all $p\in\PP$ and $n,m\in\omega$;
\item $\bigl(\delta\eqs{p,n,d}\wedge\tau\eqs{p,n,d+j}\wedge\delta\eqs{q,n',d'}\bigr)\rightarrow\tau\eqs{q,n',d'+j}$, for all $p,q\in\PP$ and $n,n',d,d',j\in\omega$.
\end{enumerate}
The sentences (G1) say that $\Dd(p,n;A)\le\Tf(p,n;A)$. The sentences (G2) say that if $\Tf(p,n;A)=\Dd(p,n;A)+j$, where $\Dd(p,n;A)$ and $j$ are finite, then $\Tf(q,n';A)=\Dd(q,n';A)+j$ whenever $\Dd(q,n';A)$ is finite.

\begin{corollary}\label{cor:axioms}
An abelian group is pseudo-finitely generated if and only if it is a model of $\Sigma_{\mathrm{fg}}$. Consequently, $\Sigma_{\mathrm{fg}}$ axiomatizes the theory $\Th(\Kfg)$ of all finitely generated abelian groups, and this theory is decidable.
\end{corollary}

\begin{proof}
By Theorem~\ref{thm:fg} we have to show that a group $A$ is a model of $\Sigma_{\mathrm{fg}}$ if and only if condition (2) of that theorem holds for some $k\in\ob$. If (2) holds for $k$, then (G1) is clear, and under the premise of (G2) we have $k=j$, so (G2) holds as well. Conversely, let $A$ be a model of $\Sigma_{\mathrm{fg}}$. If $\Tf(p,n;A)=\infty$ for all $p$ and $n$, then (2) holds with $k=\infty$. Otherwise choose $p$ and $n$ with $\Tf(p,n;A)<\infty$; by (G1), $d=\Dd(p,n;A)$ is finite and $\Tf(p,n;A)=d+j$ for some $j\in\omega$. For any $q$ and $n'$, if $\Dd(q,n';A)$ is finite, then $\Tf(q,n';A)=\Dd(q,n';A)+j$ by (G2), and if $\Dd(q,n';A)=\infty$, then $\Tf(q,n';A)=\infty$ by (G1). So (2) holds with $k=j$. The statement about $\Th(\Kfg)$ now follows from Lemma~\ref{lem:pseudo}.

For decidability, note that $\Sigma_{\mathrm{fg}}$ is a recursive set of sentences, so $\Th(\Kfg)$ is recursively enumerable. On the other hand, a sentence $\sigma$ does not belong to $\Th(\Kfg)$ if and only if $\neg\sigma$ holds in some group $G=\Z^{k}\oplus F$ with $k\in\omega$ and $F$ finite. By Theorem~\ref{thm:Szm} and Lemmas~\ref{lem:sent} and~\ref{lem:blocks}, the complete theory of $G$ is axiomatized, uniformly and effectively in $k$ and $F$, by the axioms of abelian groups, by those sentences $\tau_{p,n,m}$, $\delta_{p,n,m}$, $\upsilon_{p,n,m}$ and their negations which are true in $G$, and by the sentences deciding for each $m\ge1$ whether $mG=0$. Hence the complement of $\Th(\Kfg)$ is recursively enumerable as well.
\end{proof}

\begin{remark}\label{rem:Ershov}
The decidability of $\Th(\Kfg)$ can also be derived from the results of Ershov \cite{Ers} on the decidability of the elementary theories of classes of abelian groups: it suffices to apply his theorem on finite direct sums to the class consisting of the group $\Z$ and of the cyclic groups of prime power order.
\end{remark}

\section{Artinian groups, groups with finite torsion, and direct sums}\label{sec:other}

The classes $\Kart$, $\Kft$ and $\Kfg\oplus\Kart$ are treated in the same way as $\Kfg$. The role of Lemma~\ref{lem:index} is played by the following inequalities.

\begin{lemma}\label{lem:ineq}
Let $A$ be a group, $p$ a prime and $n\in\omega$.
\begin{enumerate}[label=\textup{(\roman*)}]
\item If $A$ is the direct sum of a divisible group and a finite group, in particular if $A$ is Artinian, then $\Tf(p,n;A)\le\Dd(p,n;A)$.
\item If the torsion subgroup of $A$ is finite, then $\Tf(p,n;A)\ge\Dd(p,n;A)$.
\item If $A=G\oplus C$, where $G$ is finitely generated of rank $k$ and $C$ is Artinian, then $k\le\Tf(p,n;A)\le\Dd(p,n;A)+k$.
\end{enumerate}
\end{lemma}

\begin{proof}
(i) Let $A=D\oplus F$ with $D$ divisible and $F$ finite. Then $\Tf(p,n;D)=0$, so by Lemmas~\ref{lem:blocks}(i) and~\ref{lem:index}(i) we get $\Tf(p,n;A)=\Tf(p,n;F)=\Dd(p,n;F)\le\Dd(p,n;A)$.

(ii) Let $B=p^nA$ and let $T$ be the $p$-component of the torsion subgroup of $B$; it is finite. Clearly $T[p]=B[p]$. Moreover, $T\cap pB=pT$: if $t=pb$ with $t\in T$ and $b\in B$, then the order of $b$ is a power of $p$, so $b\in T$. Hence $T/pT$ embeds into $B/pB$, and $\dim T/pT=\dim T[p]$ by Lemma~\ref{lem:index}(i). Therefore $\Dd(p,n;A)=\dim T[p]=\dim T/pT\le\dim B/pB=\Tf(p,n;A)$.

(iii) We have $A\cong\Z^{k}\oplus F\oplus D$ with $F$ finite and $D$ divisible. As in (i), $\Tf(p,n;A)=k+\Dd(p,n;F)$ and $\Dd(p,n;F)\le\Dd(p,n;A)$.
\end{proof}

\begin{theorem}\label{thm:other}
Let $A$ be an abelian group.
\begin{enumerate}[label=\textup{(\alph*)}]
\item The following are equivalent: $A$ is pseudo-Artinian; $A$ is elementarily equivalent to an ultraproduct of groups each of which is the direct sum of a divisible group and a finite group; $\Tf(p;A)\le\Dd(p;A)$ for all primes $p$.
\item The following are equivalent: $A$ is pseudo-$\Kft$; $A$ is pseudo-$(\Kz\cap\Kft)$; $\Tf(p;A)\ge\Dd(p;A)$ for all primes $p$.
\item $A$ is pseudo-$(\Kfg\oplus\Kart)$ if and only if $\Tf(p;A)\le\Dd(p;A)+\Tf(q;A)$ for all primes $p$ and $q$.
\end{enumerate}
\end{theorem}

\begin{proof}
\emph{Necessity.} Let $A\equiv A^{*}=\prod_{i\in I}A_i/\cU$. By Lemmas~\ref{lem:sent} and~\ref{lem:ultra} the level invariants of $A$ are the limits along $\cU$ of the level invariants of the groups $A_i$. If all $A_i$ are direct sums of divisible and finite groups, then Lemma~\ref{lem:ineq}(i) and the monotonicity of $\lim_\cU$ give $\Tf(p,n;A)\le\Dd(p,n;A)$ for all $n$, and taking minima over $n$ we get $\Tf(p;A)\le\Dd(p;A)$. In the same way Lemma~\ref{lem:ineq}(ii) gives $\Tf(p;A)\ge\Dd(p;A)$ if all $A_i$ belong to $\Kft$. Finally, let $A_i=G_i\oplus C_i$ with $G_i$ finitely generated and $C_i$ Artinian, and put $k=\lim_\cU\rk(G_i)$. By Lemma~\ref{lem:ineq}(iii) and the monotonicity and additivity of $\lim_\cU$ we have $k\le\Tf(p,n;A)\le\Dd(p,n;A)+k$ for all $p$ and $n$, hence
\begin{equation}\label{eq:k}
k\le\Tf(p;A)\le\Dd(p;A)+k\quad\text{for all primes }p,
\end{equation}
and therefore $\Tf(p;A)\le\Dd(p;A)+k\le\Dd(p;A)+\Tf(q;A)$ for all $p$ and $q$.

\emph{Sufficiency.} In each case we apply Lemma~\ref{lem:real}(ii) to a code with $u_{p,n}=\Uu(p,n;A)$ and $\varepsilon=\varepsilon_A$.

(a) Let $\Tf(p;A)\le\Dd(p;A)$ for all $p$. Take $k=0$, $a_p=\Tf(p;A)$, $c_p=0$, and choose $b_p\in\ob$ with $\Tf(p;A)+b_p=\Dd(p;A)$. Then \eqref{eq:match} holds, and the groups $A_i(\dd)$ are Artinian.

(b) Let $\Tf(p;A)\ge\Dd(p;A)$ for all $p$. Take $k=0$, $a_p=\Dd(p;A)$, $b_p=0$, and choose $c_p\in\ob$ with $\Dd(p;A)+c_p=\Tf(p;A)$. Then \eqref{eq:match} holds, and each $A_i(\dd)$ is the direct sum of a finite group and of finitely many groups $\Z[1/N_{i,p}]$, so it belongs to $\Kz\cap\Kft$.

(c) Let $\Tf(p;A)\le\Dd(p;A)+\Tf(q;A)$ for all $p$ and $q$, and put $k=\min_q\Tf(q;A)$; then \eqref{eq:k} holds. If $k=\infty$, then $\Tf(p;A)=\infty=\Dd(p;A)+k$ for all $p$, so $A$ is pseudo-finitely generated by Theorem~\ref{thm:fg} and, a fortiori, pseudo-$(\Kfg\oplus\Kart)$. Let $k<\infty$. Choose $a_p\in\ob$ with $k+a_p=\Tf(p;A)$; then $a_p\le\Dd(p;A)$ by \eqref{eq:k}, and we choose $b_p\in\ob$ with $a_p+b_p=\Dd(p;A)$. With $c_p=0$ condition \eqref{eq:match} holds, and $A_i(\dd)$ is the direct sum of $\Z^{k\wedge i}$, a finite group and finitely many quasicyclic groups.
\end{proof}

\begin{corollary}\label{cor:relations}
For an abelian group $A$ the following conditions are equivalent:
\begin{enumerate}[label=\textup{(\arabic*)}]
\item $A$ is pseudofinite;
\item $A$ is pseudo-finitely generated and pseudo-Artinian;
\item $A$ is pseudo-Artinian and pseudo-$\Kft$.
\end{enumerate}
\end{corollary}

\begin{proof}
(1)$\Rightarrow$(2) is trivial, and (2)$\Rightarrow$(3) holds because $\Kfg\subseteq\Kft$. If (3) holds, then $\Tf(p;A)=\Dd(p;A)$ for all $p$ by Theorem~\ref{thm:other}, and $A$ is pseudofinite by Theorem~\ref{thm:fg}.
\end{proof}

Thus the equality $\Kfin=\Kfg\cap\Kart$ survives the passage to the ``pseudo'' classes. The following examples, which are read off from Theorems~\ref{thm:fg} and~\ref{thm:other} and Lemma~\ref{lem:blocks}, separate the classes considered.

\begin{example}\label{ex:all}
Let $p\ne q$ be primes. We say for short that a group has type \emph{fin}, \emph{fg}, \emph{art}, \emph{ft} or \emph{fg${}\oplus{}$art} if it is pseudo-$\cK$ for $\cK=\Kfin$, $\Kfg$, $\Kart$, $\Kft$ or $\Kfg\oplus\Kart$, respectively.

(1) $\Z$ has types fg, ft and fg${}\oplus{}$art, and it has neither type fin nor type art.

(2) $\Zpinf{p}$ has types art and fg${}\oplus{}$art only.

(3) $\loc{p}$ and $\Z[1/p]$ have type ft only. In particular, the minimax group $\Z[1/p]$ does not have type fg${}\oplus{}$art: here $\Tf(q)=1$ and $\Dd(q)+\Tf(p)=0$.

(4) $\Z\oplus\Zpinf{p}$ has types ft and fg${}\oplus{}$art, and it has neither type fg nor type art.

(5) $\Zpinf{p}\oplus\loc{p}$ and $\Q$ have all five types.

(6) $\loc{p}\oplus\Zpinf{q}$ has none of the five types: $\Tf(p)=1>0=\Dd(p)+\Tf(q)$ and $\Tf(q)=0<1=\Dd(q)$.
\end{example}

\begin{remark}\label{rem:ax}
By Lemma~\ref{lem:rec}(ii), we have $\Tf(p;A)\le\Dd(p;A)$ if and only if $\Tf(p,n;A)\le\Dd(p,n;A)$ for all $n\in\omega$, and similarly for the opposite inequality. Hence, by Theorem~\ref{thm:other} and Lemma~\ref{lem:pseudo}, the theory of all Artinian abelian groups is axiomatized by the axioms of abelian groups together with the sentences $\tau_{p,n,m}\rightarrow\delta_{p,n,m}$, the theory of the class $\Kft$ by the axioms of abelian groups together with the sentences $\delta_{p,n,m}\rightarrow\tau_{p,n,m}$, and the theory of all finite abelian groups by all these sentences together. In other words, an abelian group is pseudofinite if and only if for every prime $p$ and every $n$ the groups $p^nA/p^{n+1}A$ and $(p^nA)[p]$ are either both infinite or finite of the same order.
\end{remark}

Let $\Ktor$ be the class of all torsion abelian groups and $\Kprof$ the class of all profinite abelian groups, the latter being regarded as abstract groups, that is, as structures of the language $L$. We denote by $J_\ell$ the group of $\ell$-adic integers.

\begin{proposition}\label{prop:torprof}
$\Th(\Kart)=\Th(\Ktor)$ and $\Th(\Kft)=\Th(\Kprof)$. Consequently, an abelian group $A$ is pseudo-torsion if and only if $\Tf(p;A)\le\Dd(p;A)$ for all primes $p$, and $A$ is pseudo-profinite if and only if $\Tf(p;A)\ge\Dd(p;A)$ for all primes $p$.
\end{proposition}

\begin{proof}
By Lemma~\ref{lem:pseudo} and Theorem~\ref{thm:other}, it suffices to prove four statements: every Artinian group is pseudo-torsion, every torsion group is pseudo-Artinian, every profinite group is pseudo-$\Kft$, and every group from $\Kft$ is pseudo-profinite. The first one is trivial, since $\Kart\subseteq\Ktor$.

Let $A$ be a torsion group. As shown in the proof of Corollary~\ref{cor:special}(ii), for every prime $p$ either $\Tf(p;A)=0$ or $\Tf(p;A)=\Dd(p;A)=\infty$. Thus $\Tf(p;A)\le\Dd(p;A)$ for all $p$, and $A$ is pseudo-Artinian by Theorem~\ref{thm:other}(a).

Let $G$ be a profinite abelian group and $p$ a prime; we show that $\Tf(p;G)\ge\Dd(p;G)$. Suppose that $\Tf(p;G)<\infty$. By Lemma~\ref{lem:rec}(iii) there is $N$ such that $\Uu(p,n;G)=0$ for all $n\ge N$, and by Lemma~\ref{lem:rec}(iv) the group $H=p^NP$ is divisible, where $P$ is the $p$-component of the torsion subgroup of $G$. The image of $H$ under a homomorphism of $G$ onto a finite group is a divisible finite group, so it is trivial. Since the continuous homomorphisms of $G$ onto finite groups separate the points of $G$, we get $H=0$. Hence $\Dd(p,N;G)=\dim\,(p^NP)[p]=0$ and $\Dd(p;G)=0$. Thus $\Tf(p;G)\ge\Dd(p;G)$ for all $p$, and $G$ is pseudo-$\Kft$ by Theorem~\ref{thm:other}(b).

Finally, by Theorem~\ref{thm:other}(b) every group from $\Kft$ is the limit of a sequence of groups of the form $F\oplus\Z[1/N_1]\oplus\dots\oplus\Z[1/N_s]$ with $F$ finite. For $N\ge1$ let $\Pi_N$ be the direct product of the groups $J_\ell$ over all primes $\ell$ not dividing $N$. This is a profinite group; it is torsion-free and unbounded, and $\dim\Pi_N/q\Pi_N$ is $1$ if $q$ does not divide $N$ and $0$ otherwise, because $qJ_\ell=J_\ell$ for $\ell\ne q$ and $J_q/qJ_q\cong\Z/q\Z$. Hence $\Pi_N\equiv\Z[1/N]$ by Lemma~\ref{lem:blocks}(iv) and Theorem~\ref{thm:Szm}, and by Lemma~\ref{lem:conv} the profinite group $F\oplus\Pi_{N_1}\oplus\dots\oplus\Pi_{N_s}$ is elementarily equivalent to $F\oplus\Z[1/N_1]\oplus\dots\oplus\Z[1/N_s]$. Therefore every group from $\Kft$ is pseudo-profinite.
\end{proof}

\begin{remark}\label{rem:Basarab}
The models of the elementary theories of the classes of torsion and of profinite abelian groups were characterized by Basarab \cite{Bas77} in terms of elementary invariants; pseudo-torsion groups are also discussed in \cite[\S3]{HR}. By Proposition~\ref{prop:torprof}, Theorem~\ref{thm:other}(a),(b) gives such characterizations in terms of the invariants $\Tf$ and $\Dd$, and the sentences of Remark~\ref{rem:ax} axiomatize these two theories. Together with Corollary~\ref{cor:relations} this shows that an abelian group is pseudofinite if and only if it is both pseudo-torsion and pseudo-profinite.
\end{remark}

\section{Concluding remarks}\label{sec:concl}

All approximations of abelian groups constructed above are uniform in two respects: the approximating sequences are written down explicitly in terms of the Szmielew invariants of the group, and they work for every non-principal ultrafilter. In the terminology of \cite{Sud}, Theorem~\ref{thm:mm} says that the theory of every abelian group either is the theory of a group from $\Kz$ or is approximated by the family of theories of groups from $\Kz$.

By Proposition~\ref{prop:dense}, a class $\cK$ closed under finite direct sums approximates all abelian groups as soon as it contains the finite cyclic groups of prime power order and approximates the groups $\Zpinf{p}$ and $\loc{p}$. For these two groups only the level $0$ has to be tested. Indeed, let $G$ be a group and $r$ a prime. By Lemma~\ref{lem:rec}(i), if one of the numbers $\Tf(r,0;G)$ and $\Dd(r,0;G)$ is zero, then $\Uu(r,n;G)=0$, $\Tf(r,n;G)=\Tf(r,0;G)$ and $\Dd(r,n;G)=\Dd(r,0;G)$ for all $n$; and if the pair $(\Tf(r,0;G),\Dd(r,0;G))$ is $(1,0)$ or $(0,1)$, then $G$ is unbounded. Hence, by Lemmas~\ref{lem:pseudo} and~\ref{lem:conv}, the group $\loc{p}$ is pseudo-$\cK$ if and only if for every finite set $\pi$ of primes different from $p$ the class $\cK$ contains a group $G$ such that $\Tf(p,0;G)=1$, $\Dd(p,0;G)=0$ and $\Tf(r,0;G)=\Dd(r,0;G)=0$ for all $r\in\pi$; for $\Zpinf{p}$ the roles of $\Tf(p,0;G)$ and $\Dd(p,0;G)$ are interchanged. By Lemma~\ref{lem:ineq}(iii), no group from $\Kfg\oplus\Kart$ satisfies these conditions for $\loc{p}$ with non-empty $\pi$, whereas the groups $\Z[1/N]$ with suitable $N>1$ do. Note that, up to isomorphism, $\Kfg\oplus\Kart$ is exactly what remains of the class $\Kz$ when all the groups $\Z[1/N]$ with $N>1$ are excluded from the list of admissible summands.

We conclude with a question on non-abelian groups. For the structure of soluble minimax groups we refer to \cite{Rob,LR}; see also \cite{BL,Raz,DM}. Recall that for non-abelian groups one also considers the maximal and the minimal condition on normal subgroups; for properties of this kind which are inherited by normal subgroups of finite index see \cite{Wil}.

\begin{question}
Which soluble groups are elementarily equivalent to ultraproducts of polycyclic groups, of Chernikov groups, or of soluble minimax groups? In particular, is there an analogue of Theorem~\ref{thm:fg} for the class of finitely generated nilpotent groups of class at most $2$? Here the groups of class exactly $2$ should not be singled out: the sentence expressing non-commutativity holds in all of them, so that no abelian group is elementarily equivalent to an ultraproduct of such groups.
\end{question}

\section{Acknowledgments}

The authors thank the participants of the seminar on model theory named after Academician A.D. Taimanov (Astana, L.N. Gumilyov ENU).
The authors presented the main ideas of this article—including those concerning pseudofinite abelian groups—at seminars held at Peking University (Beijing, December 2025) and the Vietnam National University (Hanoi, December 2026), as well as at model theory workshops at Fudan University (Shanghai, October 2025), the Alatoo Model Theory Day (Bishkek, November 2026), and Nazarbayev University (Astana, September 2026).

The research was supported by the Science Committee of the MSHE RK (Grant No. AP26194247).

\end{document}